\documentclass[12pt,reqno]{amsart}
\usepackage{amssymb}
\usepackage{color}
\usepackage[all]{xy}
\usepackage{amsmath}

 \rm

\renewcommand{\(}{\left(}
\renewcommand{\)}{\right)}
\renewcommand{\[}{\left[}
\renewcommand{\]}{\right]}

\renewcommand{\bar}{\overline}
\newcommand{\abs}[1]{\left\lvert#1\right\rvert}
\newcommand{\norm}[1]{\left\lVert#1\right\rVert}
\newcommand{\st}{\:|\:}

\newcommand{\C}{{\mathbb{C}}}
\newcommand{\R}{{\mathbb{R}}}

\newcommand{\N}{{\mathbb{N}}}

\renewcommand{\phi}{\varphi}

\theoremstyle{plain}
\newtheorem{thm}{Theorem}[section]
\newtheorem{lem}[thm]{Lemma}
\newtheorem{prop}[thm]{Proposition}

\theoremstyle{definition}

\theoremstyle{remark}
\newtheorem{rem}[thm]{Remark}

\title[Unique continuation inequalities for Hartree equations]
{Unique continuation inequalities for Hartree equations based on Uncertainty
principles}

\author{Divyang G. Bhimani and Manish Chaurasia}

\address{Divyang G. Bhimani, Department of Mathematics, Indian Institute of Science Education and Research, Pune 411008, India}
\email{divyang.bhimani@iiserpune.ac.in}

\address{Manish Chaurasia, Department of Mathematics, 
Visvesvaraya National Institute of Technology, 
Nagpur 440010, India}
\email{manish2700c@gmail.com}

\begin{document}

\begin{abstract}
In this paper, by employing a quantitative uncertainty principle, we establish unique continuation inequalities at two distinct points in time for the
Hartree equations. 
\end{abstract}

\maketitle

\section{Introduction}
The {\it principle of unique continuation} asserts, 
 broadly speaking, that the behavior of a solution to a PDE on a suitably 
 restricted subset of a domain can uniquely determine the solution throughout
 the entire domain.
 On the other hand, the {\it uncertainty principle} in harmonic analysis states that 
 a non-zero function and its Fourier transform cannot both be sharply localized.  
 These two concepts are deeply and naturally interconnected, 
 as recent developments have revealed. 
 The aim of this paper is to establish 
 unique continuation estimates for the 
Hartree equations at two distinct points in time by exploring this connection.
 Before stating our main result, we briefly discuss the motivation behind this study 
 and review some related work.
 
In \cite{Hardy}, Hardy proved that a nonzero function and its Fourier transform 
cannot both exhibit arbitrarily Gaussian decay. Cowling and Price established 
an $L^2$-version of this result in \cite{Cowling-Price}. 
More Recently, Escauriaza, Kenig, Ponce, and Vega investigated this uncertainty 
principle in the context of evolution equations; see \cite{Escauriaza.et.al.-2006, Escauriaza.et.al.-2008, Escauriaza.et.al.-2010}.
In one of their result they showed that if $u$
is a solution to the problem
\begin{equation}\label{E:SE}
i\partial_t u + \Delta u +Vu =0 \quad (t,x)\in (0,1)\times \R^d,
\end{equation}
under suitable conditions on $V$ and satisfies
\begin{equation*}
\norm{u(0,x)e^{\abs{x}^2/\alpha^2}}_{L^{2}(\R^d; \C)} +
\norm{u(1,x)e^{b\abs{x}^2/\beta^2}}_{L^{2}(\R^d);\C}<\infty
\end{equation*}
for $\alpha, \beta>0$ and $\alpha\beta<4$, then $u\equiv 0$. 
This result can be viewed as a qualitative unique continuation principle based 
on the behavior of solutions at two distinct times. Building on these ideas, 
Cowling, Escauriaza, Kenig, Ponce, and Vega provided a real-variable proof 
of Hardy's uncertainty principle in \cite{Cowling.et.al.-2010}.

Another aspect of the uncertainty principle concerns the smallness of a function and 
its Fourier transform, as well as the corresponding phenomenon for solutions to 
evolution equations. A fundamental qualitative result in this direction, from the 
perspective of the uncertainty principle, is due to Benedicks, who proved that a 
nonzero function and its Fourier transform cannot both have finite support; see \cite{Benedicks}.
The study of support theorems in the context of nonlinear Schr\"odinger equations 
has been 
pursued in \cite{Kenig.et.al-2003, Ionescu-Kenig-2004, Ionescu-Kenig-2006}. 
For instance, by establishing suitable Carleman estimates, the authors proved that if 
$u$ solves equation \eqref{E:SE}, with $V$ satisfying appropriate assumptions, 
and if $u(0,x), u(1,x)\equiv 0$ on a suitable domain, then 
$u\equiv 0$.
On the other hand, a quantitative version of Benedicks' theorem, 
established by Amrein and Berthier in \cite{Amrein-Berthier}, 
takes the following form.

\begin{equation*}
\int_{\R^d} \abs{f(x)}^2 dx \le C \(\int_{E^c} \abs{f(x)}^2 dx + 
\int_{F^c} \abs{\widehat{f}(\xi)}^2 d\xi\),
\end{equation*}
for $E$ and $F$ measurable subsets of $\R^d$ of finite Lebesgue measures, 
and some constant $C=C(d,E,F)>0$. 
With such an estimate, the uniqueness of $f$
 follows immediately when $f$ and $\widehat{f}$ are supported on 
$E$ and $F$, respectively.
Later, Nazarov improved this result in \cite{Nazarov} by showing that the constant 
in the above estimate can be chosen to be
$$C(d,E,F)= ce^{c\abs{E}\abs{F}},$$
for some absolute constant $c>0$.
Nazarov's uncertainty principle was subsequently generalized to 
higher dimensions by Jaming in \cite{Jaming}.

Recently, Wang, Wang, and Zhang \cite{Wang.et.al} showed that 
Nazarov's uncertainty principle, in the case where $E$ and $F$
are balls, is equivalent to a unique continuation inequality at two distinct 
points in time for the equation (\ref{E:SE}) with $V=0$. 
Indeed, they proved that there exists a constant $C=C(d)>0$ such that 
for all $T>0$ and for all $r_1,r_2>0$, and for all $u(t,x)$ solutions of 
equation (\ref{E:SE}) with $V=0$, the following estimate holds.
\begin{equation}\label{E:N-estimate}
\int_{\R^d} \abs{u(0,x)}^2 dx \le C  e^{Cr_1r_2/T}
\(\int_{\abs{x}\ge r_1} \abs{u(0,x)}^2 dx + 
\int_{\abs{x}\ge r_1} \abs{u(T,x)}^2 dx\).
\end{equation}
Later, for the nonzero potential ($V\neq 0$), Huang and Soffer 
\cite{Huang-Soffer} proved (\ref{E:N-estimate}) with the assumption 
that $r_1r_2 \sim T$. Very recently, Wang, Li, and Huang 
\cite{Wang-Li-Huang}, started this study for the nonlinear Schr\"odinger
equations. In their paper, they considered the following problem:
\begin{equation}\label{E:Case-problem}
\begin{cases}
i\partial_t u + \Delta u = F(\abs{u}^2)u, & 
(t,x)\in \R\times\R^d\\
u(0,x) = u_0(x).
\end{cases}
\end{equation}
Under certain conditions on $F$, they proved a unique continuation 
inequality of the form (\ref{E:N-estimate}) at two distinct points in time, 
with an implicit constant. This result can be viewed as an 
Amrein–Berthier-type uncertainty principle for solutions of the 
above problem; see \cite[Theorem 1]{Wang-Li-Huang}.
For the case of a power-type nonlinearity, they obtained an explicit 
constant for a variant of (\ref{E:N-estimate}); 
see \cite[Theorem 1.3]{Wang-Li-Huang}.
Motivated by this work, we investigate unique continuation inequalities for the 
nonlocal nonlinearity, particularly, we consider the following problem 
for the Hartree equations:
\begin{equation}\label{E:Case-problem}
\begin{cases}
i\partial_t u + \Delta u = \(K\ast \abs{u}^{2m}\)u, & 
(t,x)\in \R\times\R^d, \quad m\in\N \\
u(0,x) = u_0(x),
\end{cases}
\end{equation}
when $K\in L^1(\R^d)+L^2(\R^d)$. 
The class of functions $L^1(\R^d)+L^2(\R^d)$ includes singular kernels. 
Indeed, it is not difficult to see that
\begin{equation*}
K(x) = \frac{1}{\abs{x}^{\delta}} \in L^1(\R^d)+L^2(\R^d) 
\quad \text{for} \quad \frac{d}{2}<\delta<d.
\end{equation*}
The significance of this equation can be seen, in particular, in the 
quantum theory of boson stars, as well as in atomic and nuclear physics.
The study of Hartree equations dates back to the works of Chadam and Glassey
 \cite{Chadam-Glassey}, and Ginibre and Velo \cite{Ginibre-Velo}. 
 Subsequently, various aspects of these equations, including local and 
 global well-posedness, regularity, and scattering theory, have been investigated;
  see, for instance, 
  \cite{Hayashi, Hayashi-Naumkin, Ginibre, Bhimani-2016, Manna-2019, Manna-2022, Bhimani-Haque} and the references therein. 
In the recent past, in \cite{Sasaki}, analytic solutions to the equation 
(\ref{E:Case-problem}) were investigated.
To the best of our knowledge, the uncertainty principle for the equation
 (\ref{E:Case-problem}) has not yet been investigated. 
 In this note, we establish the following Nazarov-type uncertainty 
 principle for the Hartree equations.
\begin{thm}\label{T:Nazarov-Hartree}
Let $r,M>0$, and $\lfloor \frac{d}{2} \rfloor + 1 \le l \in \N$. 
Let $m\in\N$ and let $K\in L^1(\R^d)+L^2(\R^d)$. 
Let $u_0\in H^l(\R^d)$.
Then, there exists constants 
$C_1=C_1(m,d,K)>0$, $C_2=C_2(d)>0$, $\theta_0=\theta_0(d)\in (0,1)$, and
$C_3=C_3(m,d,K)>0$ 
such that the equation (\ref{E:Case-problem}) has a unique solution 
$u\in C([-T,T]; H_x^l(\R^d))$ with lifespan
\begin{equation*}
T =\frac{1}{C_1\( (1+2^{-l}M^{-l})\norm{u_0}_{H^l}\)^{2m}}
\end{equation*}
which satisfies the following inequality for $t\in (0,T]$.
\begin{equation*}
\int_{\R^d} \abs{u_0(x)}^2 dx
\le
L_1\(\int_{\abs{x}\ge r} \abs{u(t,x)}^2 dx\)^{\theta}
+
L_2 \(\int_{\abs{x}\ge M}\abs{u_0(x)}^2 dx\)^{\theta},
\end{equation*}
where
$\theta = \theta_0^{1+\frac{Mr}{t}}$, and
\begin{equation*}
\begin{aligned}
L_1 =&\; C_2 \(1+\(\frac{Mr}{t}\)^d\)
\[\( (1+2^{-l}M^{-l}) \norm{u_0}_
{H^{l}(\R^d)}\)^2\]^{1-\theta},\\
L_2 =&\; 2e^{C_3t M^l \((1+2^{-l}M^{-l})^{2m+1}-1\) \norm{u_0}_{H^l}^{2m}}
\(4L_1+\(\int_{\R^d}\abs{u_0}^2 dx\)^{1-\theta}\).
\end{aligned}
\end{equation*}
\end{thm}
\begin{rem}
Observe that if $\norm{u(0,\cdot)}_{L^2(\abs{x}\ge r_1)}$ and 
$\norm{u(t,\cdot)}_{L^2(\abs{x}\ge r_2)}$ are sufficiently small for some $r_1,r_2>0$,
then $\norm{u(t,\cdot)}_{L^2(\R^d)}$ is also small. In fact, if a 
solution of equation (\ref{E:Case-problem}) has compact supports at two different 
times then $u\equiv 0$. Similar uniqueness results have been established for the 
KdV and generalized KdV-type equations using different methods; 
see, for instance, \cite{Zhang-1992, Bourgain-1997}.
\end{rem}

{\bf Strategy of the Proof.} The proof is divided into three main parts. 
In the first part, we employ a quantitative uncertainty principle to establish an 
$L^2$-bound for the solutions in a neighborhood of the spatial origin. 
This is achieved by exploiting the smoothness in the solutions through the 
$\mathbb{J}$-operator.
In the second part, we establish an 
$L^2$-bound for the solutions away from the spatial origin by 
using the local well-posedness theory in Sobolev spaces, together 
with some classical estimates.
Finally, in the third part, we combine the estimates obtained in the first 
two parts to complete the proof.

{\bf Notations.} The Fourier transform is defined by 
$\widehat{f}(\xi) = \int_{\R^d} e^{-i\xi\cdot x} f(x) dx$. 
The operation $\ast$ denotes the convolution on $\R^d$.
We use $W^{l,p}(\R^d)$ to denote the Sobolev space: weak derivatives
of order up to  $l$ are in $L^p(\R^d)$. 
When $p=2$, we use the notation $H^l$ (sometimes $H^l_x$).
We shall write $A\lesssim_a B$ to mean that there is a constant $C=C(a)>0$
such that $A\le CB$ and $A\lesssim B$ to mean the same with an absolute 
constant.

\section{Basic Framework}
In this section, we set up the framework within which part of our analysis will 
be carried out. We also recall a useful result. 
Specifically, we begin by recalling the definition of the $Z^{l,M,T}$
spaces, which play a central role in establishing the analytic smoothness of
compactly supported solutions to (\ref{E:Case-problem}). 
These spaces arise naturally in the study of analytic smoothness; see
\cite{Hoshino, Sasaki, Hayashi-1990, Hayashi-Saitoh, Hayashi-1992, Wang-Li-Huang}. For any multi-index
$\alpha=(\alpha_1,\alpha_2,\dots,\alpha_d)\in\N^d$, we shall denote
$\abs{\alpha} = \alpha_1 + \alpha_2+\dots+\alpha_d$,
$\alpha! = \alpha_1!\alpha_2!\dots\alpha_d!$, and
$x^{\alpha} = x^{\alpha_1}x^{\alpha_2}\dots x^{\alpha_d}$ 
for $x\in\R^d$. For any $j,k\in\N$, we set
\begin{equation*}
\mathbb{J}_j^{k} = \(x_j+2it\partial_{x_j}\)^k.
\end{equation*}
With this, for $\alpha\in\N^d$, we define
\begin{equation*}
\mathbb{J}^{\alpha} = 
\mathbb{J}_1^{\alpha_1}\mathbb{J}_2^{\alpha_2}\dots 
\mathbb{J}_d^{\alpha_d}.
\end{equation*}
The operator $\mathbb{J}^{\alpha}$ can be written in the following form.
\begin{equation*}
\mathbb{J}^{\alpha}=
\begin{cases}
x^{\alpha}, & t=0\\
e^{i\abs{\cdot}^2/4t} (2it\partial_x)^{\alpha} e^{-i\abs{\cdot}^2/4t},&
t\neq 0.
\end{cases}
\end{equation*} 
For every $l\in\N$, $M>0$, $T\ge 0$, $Z^{l,M,T}$ consists all functions
such that
\begin{equation*}
\norm{u}_{Z^{l,M,T}} = \sum_{\alpha\in\N^d} \sup_{[0,T]} 
\frac{\norm{\mathbb{J}^{\alpha}u(t)}_{H^l(\R^d)}}{\alpha! M^{\abs{\alpha}}}
<\infty.
\end{equation*}
It has been shown in \cite[Lemma A.1]{Wang-Li-Huang} that $Z^{l,M,T}$
spaces are Banach spaces. 

In \cite[Theorem 1.2]{Wang.et.al}, Wang, Wang, and Zhang established 
a quantitative uncertainty principle. 
In \cite{Wang-Li-Huang}, this result was suitably modified to obtain 
an estimate in terms of the $Z^{l,M,T}$ spaces, 
which was then used to prove one of their main results. 
We also require this estimate in order to establish our main result. 
We now state this result.
\begin{lem}\cite[Lemma 3.4]{Wang-Li-Huang}\label{L:Z-uncertainty}
Let $r>0$, $M>0$, $t>0$. There are two constants $C=C(d)>0$ and 
$\theta_0=\theta_0(d)\in (0,1)$ so that for all $u\in Z^{0,M,T}$, 
\begin{equation*}
\begin{aligned}
\int_{\R^d} \abs{u(t,x)}^2 dx \le &\; C \(1+\(\frac{Mr}{2t}\)^d\)
\(\norm{u}_{Z^{0,M,t}}^2\)^{1-\theta_0^{1+\frac{Mr}{2t}}}
\(\int_{\abs{x}\ge r} \abs{u(t,x)}^2 dx\)^{\theta_0^{1+\frac{Mr}{2t}}}.
\end{aligned}
\end{equation*}
\end{lem}

\section{Proof of the Main Theorem and Related Results}
Throughout the paper, we shall need the boundedness of the following 
bilinear operator on $H^l\times H^l$.
\begin{equation*}
T_K(f,g) = K\ast (fg).
\end{equation*}
\begin{prop}\label{P:B-HktoHk}
Let $ \lfloor \frac{d}{2} \rfloor + 1 \le l \in \N$.
Let 
$K \in L^1(\R^d) + L^2(\R^d)$.
Then, $T_K$ is bounded from $H^l\times H^l$ to $H^l$. Precisely, we have
\begin{equation*}
\norm{T_K(f,g)}_{H^l} \lesssim_{d,l,K} \norm{f}_{H^l} \norm{g}_{H^l}.
\end{equation*}
\end{prop}
\begin{proof}
For $K_1\in L^1$ and $K_2\in L^2$, write 
\begin{equation*}
K =  K_1 + K_2.
\end{equation*}
We first estimate $T_{K_1}$. Indeed, by the Young's inequality and algebra property 
for the Sobolev spaces, it follows that
\begin{equation*}
\begin{aligned}
\norm{T_{K_1}(f,g)}_{H^l} \le&\; \norm{K_1}_{L^1} \norm{fg}_{H^l}\\
\lesssim&\;_{d,l}  \norm{K_1}_{L^1} \norm{f}_{H^l} \norm{g}_{H^l}.
\end{aligned}
\end{equation*}
In order to estimate $T_{K_2}$, we first estimate $\norm{fg}_{W^{l,1}}$.
Precisely, by Leibniz's rule, Cauchy-Schwartz inequality, and Sobolev embedding, 
we obtain 
\begin{equation*}
\begin{aligned}
\norm{fg}_{W^{l,1}} \le&\; \sum_{\abs{\alpha}\le l} \sum_{\beta \le \alpha}
\frac{\alpha!}{\beta! (\alpha-\beta)!} \norm{D^{\beta}fD^{\alpha-\beta}g}_{L^1}\\
\le&\; \sum_{\abs{\alpha}\le l} \sum_{\beta \le \alpha}
\frac{\alpha!}{\beta! (\alpha-\beta)!} \norm{D^{\beta}f}_{L^2}
\norm{D^{\alpha-\beta}g}_{L^2}\\
\lesssim&\;_{d,l} \norm{f}_{H^l} \norm{g}_{H^l}.
\end{aligned}
\end{equation*}
Then a use of Young's inequality, along with the above estimate, provides us
\begin{equation*}
\begin{aligned}
\norm{T_{K_2}(f,g)}_{H^l} \le&\; \norm{K_2}_{L^2} \norm{fg}_{W^{k,1}}\\
 \lesssim&\;_{d,l} \norm{K_2}_{L^2}\norm{f}_{H^l} \norm{g}_{H^l}
\end{aligned}
\end{equation*}
Hence, we conclude that 
\begin{equation*}
\norm{T_K(f,g)}_{H^l} \lesssim_{d,l} \(\norm{K_1}_{L^1}+\norm{K_2}_{L^2}\)
\norm{f}_{H^l} \norm{g}_{H^l}.
\end{equation*}
\end{proof}
We prove the local wellposedness of the 
problem (\ref{E:Case-problem}) in $Z^{l,M,T}$ spaces, 
which will be used in the proof of the main result. 
\subsection{Local wellposedness in $Z^{l,M,T}$}
Set
\begin{equation*}
\mathcal{P}_m(a,b) = \sum_{i+j=m} a^i b^j.
\end{equation*}
We observe the following elementary useful relation.
\begin{equation}\label{E:P-relation}
\mathcal{P}_{2m-1}(a,b) + b^{2m} = 
(a+b)b\mathcal{P}_{m-1}(a^2,b^2). 
\end{equation}
\begin{lem}\label{L:nonlinear-estimate}
Let $T\ge0$, $M>0$, $m\in\N$, and $\lfloor \frac{d}{2} \rfloor + 1 \le l \in \N$. 
Let $K\in L^1(\R^d)+L^2(\R^d)$.
Then, there exists a constant $C=C(m,l,d,K)>0$ such that
\begin{equation*}
\norm{\(K\ast \abs{u}^{2m}\)u - \(K\ast \abs{v}^{2m}\)v}_{Z^{l,M,T}} 
\le  C \mathcal{P}_{2m}\(\norm{u}_{Z^{l,M,T}}, \norm{v}_{Z^{l,M,T}}\)
\norm{u-v}_{Z^{l,M,T}},
\end{equation*}
for every $u,v\in Z^{l,M,T}$. In particular, setting $v=0$, we have
\begin{equation*}
\norm{\(K\ast \abs{u}^{2m}\)u}_{Z^{l,M,T}} 
\le  C \norm{u}_{Z^{l,M,T}}^{2m+1}.
\end{equation*}
\end{lem} 
\begin{proof}
To prove the required estimate, we shall use the following decomposition
\begin{equation}\label{E:I-decomposition}
\(K\ast \abs{u}^{2m}\)u - \(K\ast \abs{v}^{2m}\)v = \mathcal{N}_1(u,v) + 
\mathcal{N}_2(u,v),
\end{equation}
where 
\begin{equation*}
\mathcal{N}_1(u,v) = \(K\ast \abs{u}^{2m}\) (u-v) \quad\text{and}\quad 
\mathcal{N}_2(u,v) = \(K\ast \(\abs{u}^{2m}-\abs{v}^{2m}\)\) v.
\end{equation*}
Thus, our tasks reduces to estimate $\norm{\mathcal{N}_1(u,v)}_{Z^{l,M,T}}$ and 
$\norm{\mathcal{N}_2(u,v)}_{Z^{l,M,T}}$. To do so, we 
need to analyze the actions of $\mathbb{J}^{\alpha}$ on  
$\mathcal{N}_1(u,v)$, and $\mathcal{N}_2(u,v)$. 
Set $\mathcal{U} = e^{-i\abs{\cdot}^2/4t}u$ and 
$\mathcal{V} = e^{-i\abs{\cdot}^2/4t}v$. 
For $p,q\in\N$ and $\eta\in\N^d$, we first observe by Leibniz's rule that
\begin{equation}\label{E:DtoJ}
\begin{aligned}
\partial_x^{\eta}\abs{u}^{2p} \abs{v}^{2q}
=&\;\sum_{\substack{
\sum_{j=1}^p (a_j+b_j) + \sum_{j=1}^q (c_j+d_j) =\eta,
}}
\frac{(2it)^{-\eta}\eta!}{\prod_{j=1}^p a_j!b_j! \prod_{j=1}^q c_j! d_j!}
\prod_{j=1}^p\(\mathbb{J}^{a_j}u\)\(\bar{\mathbb{J}^{b_j}u}\)\\
\times &\; \prod_{j=1}^q \(\mathbb{J}^{c_j}v\)\(\bar{\mathbb{J}^{d_j}v}\).
\end{aligned}
\end{equation}
Then, for $t\neq 0$, this formula and Leibniz's rule gives
\begin{equation}\label{E:N_1-exp}
\begin{aligned}
\mathbb{J}^{\alpha}\mathcal{N}_1(u,v) =&\; 
e^{i\abs{\cdot}^2/4t} (2it\partial_x)^{\alpha} \(\(K\ast \abs{u}^{2m}\)
\(\mathcal{U}-\mathcal{V}\)\)\\
=&\; e^{i\abs{\cdot}^2/4t} (2it)^{\alpha}\sum_{\beta\le\alpha} 
\frac{\alpha!}{\beta! (\alpha-\beta)!}
\(K\ast \partial_x^{\beta} \abs{u}^{2m}\)\partial_x^{\alpha-\beta}
\(\mathcal{U}-\mathcal{V}\)\\
=&\; \sum_{\substack{
\beta\leq\alpha\\
\sum_{j=1}^m\gamma_j+\delta_j=\beta
}}
 \frac{\alpha!}{\prod_{j=1}^m\gamma_j!\delta_j!(\alpha-\beta)!}
\(K\ast \(\prod_{j=1}^m\(\mathbb{J}^{\gamma_j}u\)\(\bar{\mathbb{J}^{\delta_j}u}\)\)\)
\mathbb{J}^{\alpha-\beta}\(u-v\).
\end{aligned}
\end{equation}
Therefore, by the algebra property for the Sobolev 
spaces $H^l$, and Proposition \ref{P:B-HktoHk}, we obtain
\begin{equation}\label{E:N_1-estimate}
\begin{aligned}
\norm{\mathbb{J}^{\alpha}\mathcal{N}_1(u,v)}_{H^l}
\lesssim&\;_{d,l} 
\sum_{\substack{
\beta\leq\alpha\\
\sum_{j=1}^m\gamma_j+\delta_j=\beta
}}
 \frac{\alpha!}{\prod_{j=1}^m\gamma_j!\delta_j!(\alpha-\beta)!}
 \norm{K\ast \(\prod_{j=1}^m\(\mathbb{J}^{\gamma_j}u\)
 \(\bar{\mathbb{J}^{\delta_j}u}\)\)}_{H^l}\\
&\times\norm{\mathbb{J}^{\alpha-\beta}\(u-v\)}_{H^l}\\
\lesssim&\;_{d,l,K} 
\sum_{\substack{
\beta\leq\alpha\\
\sum_{j=1}^m\gamma_j+\delta_j=\beta
}}
 \frac{\alpha!}{\prod_{j=1}^m\gamma_j!\delta_j!(\alpha-\beta)!}
 \norm{ \prod_{j=1}^m\(\mathbb{J}^{\gamma_j}u\)
 \(\bar{\mathbb{J}^{\delta_j}u}\)}_{H^l}
\norm{\mathbb{J}^{\alpha-\beta}\(u-v\)}_{H^l}\\
\lesssim&\;_{m,d, l, K} 
\sum_{\substack{
\beta\leq\alpha\\
\sum_{j=1}^m\gamma_j+\delta_j=\beta
}}
\prod_{j=1}^m
 \frac{\alpha!}{\gamma_j!\delta_j!(\alpha-\beta)!}
 \norm{\mathbb{J}^{\gamma_j}u}_{H^l}
 \norm{\mathbb{J}^{\delta_j}u}_{H^l}
\norm{\mathbb{J}^{\alpha-\beta}\(u-v\)}_{H^l}.
\end{aligned}
\end{equation}
This implies 
\begin{equation*}
\begin{aligned}
\norm{\mathcal{N}_1(u,v)}_{Z^{l,M,T}} \le&\;_{m,d,l,K}
\sum_{\substack{
\alpha\in \mathbb{N}^d,\,
\beta\leq\alpha\\
\sum_{j=1}^m\gamma_j+\delta_j=\beta
}}
\sup_{t\in [0,T]}
\prod_{j=1}^m
 \frac{1}{\gamma_j!\delta_j!(\alpha-\beta)! M^{\abs{\alpha}}}
 \norm{\mathbb{J}^{\gamma_j}u}_{H^l}
 \norm{\mathbb{J}^{\delta_j}u}_{H^l}\\
\times &\; \norm{\mathbb{J}^{\alpha-\beta}\(u-v\)}_{H^l}.
\end{aligned}
\end{equation*}
Hence, we get
\begin{equation*}
\norm{\mathcal{N}_1(u,v)}_{Z^{l,M,T}} \le 
C_1 \norm{u}_{Z^{l,M,T}}^{2m}  \norm{u-v}_{Z^{l,M,T}},
\end{equation*}
for some $C_1=C_1(m,d,l,K)>0$.
Next, we estimate $\mathcal{N}_2(u,v)$.
To do that, we write 
\begin{equation*}
\abs{u}^{2m}-\abs{v}^{2m} = \sum_{k+n=m-1}
\(\abs{u}^{2k}\abs{v}^{2n} u(\bar{u}-\bar{v})+
\abs{u}^{2k}\abs{v}^{2n} \bar{v}(u-v)\).
\end{equation*}
Then
\begin{equation*}
\begin{aligned}
\mathcal{N}_2(u,v) =&\; \sum_{k+n=m-1}\(\(K\ast\(\abs{u}^{2k}
\abs{v}^{2n} u(\bar{u}-\bar{v})\)\)v + 
\(K\ast\(\abs{u}^{2k}\abs{v}^{2n} \bar{v}(u-v)\)\)\)v\\
=&\; \sum_{k+n=m-1} \mathcal{N}_{2,1}(u,v) + \mathcal{N}_{2,2}(u,v).
\end{aligned}
\end{equation*}
We shall estimate $\mathcal{N}_{2,1}(u,v)$, and the other term
$\mathcal{N}_{2,2}(u,v)$ can be estimated similarly. To this end, following 
the calculation leading to equation (\ref{E:N_1-exp}) and applying Leibniz's 
rule together with formula (\ref{E:DtoJ}), we obtain the following.
\begin{equation*}
\begin{aligned}
\mathbb{J}^{\alpha}\mathcal{N}_{2,1}(u,v)
=&\; \sum_{\substack{
\beta\le \alpha\\
\sum_{j=1}^p (a_j+b_j) + \sum_{j=1}^q (c_j+d_j)+e+f =\beta,
}}
\frac{\alpha!}{\prod_{j=1}^k a_j!b_j! \prod_{j=1}^n c_j! d_j! (\alpha-\beta)!}
\mathbb{J}^{\alpha-\beta}v\\
\times &\;
K\ast \(\prod_{j=1}^k\(\mathbb{J}^{a_j}u\)\(\bar{\mathbb{J}^{b_j}u}\)
\prod_{j=1}^n\(\mathbb{J}^{c_j}v\)\(\bar{\mathbb{J}^{d_j}v}\)
\(\mathbb{J}^{e}u\)\(\bar{\mathbb{J}^{f}(u-v)}\)\).
\end{aligned}
\end{equation*}
Now, we estimate this analogous to the estimates done in 
(\ref{E:N_1-estimate}). That provides us 
\begin{equation*}
\begin{aligned}
\norm{\mathcal{N}_{2,1}(u,v)}_{Z^{l,M,T}} \lesssim&\;_{m,d,l,K}
\sum_{\substack{
\beta\le \alpha\\
\sum_{j=1}^p (a_j+b_j) \\+ \sum_{j=1}^q (c_j+d_j)+e+f =\beta,
}}
\sup_{t\in [0,T]}
\prod_{j_1=1}^k \prod_{j_2=1}^n
\frac{\alpha!}{ a_{j_1}!b_{j_1}! c_{j_2}! d_{j_2}! (\alpha-\beta)!M^{\abs{\alpha}}}
\\
\times &\;
\norm{\mathbb{J}^{\alpha-\beta}v}_{H^l}
\norm{\mathbb{J}^{a_{j_1}}u}_{H^l}\norm{\mathbb{J}^{b_{j_1}}u}_{H^l}
\norm{\mathbb{J}^{c_{j_2}}v}_{H^l}\norm{\mathbb{J}^{d_{j_2}}v}_{H^l}
\norm{\mathbb{J}^{e}u}_{H^l}\norm{\mathbb{J}^{f}(u-v)}_{H^l}.
\end{aligned}
\end{equation*}
Then, we have
\begin{equation*}
\norm{\mathcal{N}_{2,1}(u,v)}_{Z^{l,M,T}} \le 
C_2 \norm{u}_{Z^{l,M,T}}^{2k+1} \norm{v}_{Z^{l,M,T}}^{2n+1}  
 \norm{u-v}_{Z^{l,M,T}},
\end{equation*}
for some $C_2=C_2(m,d,l,K)>0$. Similarly, we get the following estimate 
for $\norm{\mathcal{N}_{2,2}(u,v)}_{Z^{l,M,T}}$.
\begin{equation*}
\norm{\mathcal{N}_{2,2}(u,v)}_{Z^{l,M,T}} \le 
C_3 \norm{u}_{Z^{l,M,T}}^{2k} \norm{v}_{Z^{l,M,T}}^{2n+2}  
 \norm{u-v}_{Z^{l,M,T}},
\end{equation*}
for some $C_3=C_3(m,d,l,K)>0$.
These two estimates together with equation (\ref{E:P-relation}) imply that
\begin{equation*}
\norm{\mathcal{N}_{2}(u,v)}_{Z^{l,M,T}} \le 
C_4 \(\mathcal{P}_{2m-1} \(\norm{u}_{Z^{l,M,T}}, 
\norm{v}_{Z^{l,M,T}}\)+\norm{v}_{Z^{l,M,T}}^{2m}\) 
 \norm{u-v}_{Z^{l,M,T}},
\end{equation*}
for some $C_4=C_4(m,d,l,K)>0$.
Combining this estimate, 
estimate for $\norm{\mathcal{N}_{1}(u,v)}_{Z^{l,M,T}}$ and 
initial decomposition (\ref{E:I-decomposition}), we conclude the desired estimate.
\end{proof}
\begin{prop}\label{P:LWP}
Let $M>0$, and $\lfloor \frac{d}{2} \rfloor + 1 \le l \in \N$. 
Let $K\in L^1(\R^d)+L^2(\R^d)$. Then, for every $u_0\in Z^{l,M,0}$,
there exists a constant $C=C(m,d,l,K)>0$, a lifespan
$$
T=\frac{1}{C\norm{u_0}_{Z^{l,M,0}}^{2m}}
$$
and a unique solution of (\ref{E:Case-problem}) such that
\begin{equation*}
\norm{u}_{Z^{l,M,T}} \le 
2 \norm{u_0}_{Z^{l,M,0}}.
\end{equation*}
\end{prop}
\begin{proof}
Let $T>0$ be a number to be determined later. Let
\begin{equation*}
X = \{u \st \norm{u}_{Z^{l,M,T}} \le 
2 \norm{u_0}_{Z^{l,M,0}}\}.
\end{equation*}
Define
\begin{equation*}
(\Psi u)(t) = e^{it\Delta} - i\int_{0}^t e^{i(t-s)\Delta} 
\(K\ast \abs{u}^{2m}\)u(s,\cdot) ds.
\end{equation*}
Then, from Proposition \ref{P:B-HktoHk} and Lemma 
\ref{L:nonlinear-estimate}, we obtain
\begin{equation*}
\begin{aligned}
\norm{\Psi u}_{Z^{l,M,T}} \le&\; 
\norm{e^{it\Delta}u_0}_{Z^{l,M,T}}
+ i\int_{0}^T \norm{\(K\ast \abs{u}^{2m}\)u(s,\cdot)}_{Z^{l,M,T}} ds\\
\le&\; \norm{u_0}_{Z^{l,M,T}}
+T C_1(d,l,K) C_2(m,d,l,K)\norm{u}_{Z^{l,M,T}}^{2m+1}.
\end{aligned}
\end{equation*}
Set $C_3=C_1(d,l,K) C_2(m,d,l,K)$. If $u\in X$, then, 
for $T\le \frac{1}{C_3 2^{2m+1}\norm{u_0}_{Z^{l,M,0}}^{2m}}$, 
following estimate holds.
\begin{equation*}
T C_3\norm{u}_{Z^{l,M,T}}^{2m+1} \le 
TC_3 (2 \norm{u_0}_{Z^{l,M,0}})^{2m+1}\le 
\norm{u_0}_{Z^{l,M,0}}.
\end{equation*}
This implies
\begin{equation*}
\norm{\Psi u}_{Z^{l,M,T}} \le 2 \norm{u_0}_{Z^{l,M,0}}.
\end{equation*}
Hence
\begin{equation*}
\Psi(X) \subset X.
\end{equation*}
Replicating the above arguments for 
$u, v\in X$ and 
$T\le \frac{1}{C_3 m\cdot2^{2m+1}\norm{u_0}_{Z^{l,M,0}}^{2m}}$,
we get
\begin{equation*}
\norm{\Psi u - \Psi v}_{Z^{l,M,T}} \le \frac{1}{2} 
\norm{u - v}_{Z^{l,M,T}}.
\end{equation*}
Then, by the Banach contraction principle we conclude the proof
with $C=m2^{2m+1}C_3$.  
\end{proof}

We move towards the proof of the main theorem.
\subsection{Proof of the Theorem \ref{T:Nazarov-Hartree}}
We define the cut off function $0\le \chi \le 1$ in the following way:
\begin{equation*}
\chi(x)=
\begin{cases}
0, & \abs{x}\le \frac{1}{2}\\
1, & \abs{x} \ge 1
\end{cases}
.
\end{equation*}
With this, we set $\chi_M(x) = \chi\(\frac{x}{M}\)$. 
Let $u_0\in H^l$ for some $l\ge \lfloor \frac{d}{2} \rfloor + 1$ and 
let $u$ be a solution of (\ref{E:Case-problem}). 
We shall look at the problem in two parts: solutions supported in the ball 
and outside the ball. That is, we split $u=v+w$, where 
 $v=(1-\chi_M)u$. Then, $v$ is the solution of the following problem:
\begin{equation}\label{E:v-problem}
\begin{cases}
i\partial_t v + \Delta v = \(K\ast \abs{v}^{2m}\)v\\
v(0,x) = (1-\chi_M)u_0(x)
\end{cases}
\end{equation}
and $w$ is of the following:
 \begin{equation}\label{E:w-problem}
\begin{cases}
i\partial_t w + \Delta w = \(K\ast \abs{u}^{2m}\)w + 
\(K\ast \(\(\bar{u}w-v\bar{w})\mathcal{P}_{m-1}
(\abs{u}^2,\abs{v}^2\)\)\)v\\
w(0,x) = \chi_Mu_0(x)
\end{cases}
.
\end{equation}

Now, we write the proof in steps.

{\it Step 1. Unique continuation estimates for $v$}.
From \cite[Lemma A.2]{Wang-Li-Huang}, we have
\begin{equation*}
\norm{v(0,x)}_{Z^{l,M,0}} \le 
C_0 (1+M^{-l}) \norm{u_0}_{H^{l}(\R^d)},
\end{equation*}
for some $C_0=C_0(d)>0$. Then, from Proposition \ref{P:LWP},
we know that there is a lifespan
\begin{equation*}
T =\frac{1}{C\norm{v(0,\cdot)}_{Z^{l,M,0}}^{2m}}, 
\quad\text{for some}\quad C=C(m,d,l,K)>0,
\end{equation*}
 and a unique solution $v$ 
of (\ref{E:v-problem}) such that 
\begin{equation*}
\norm{v}_{Z^{l,M,T}} \le 
2 \norm{v(0,\cdot)}_{Z^{l,M,0}}.
\end{equation*}
Now, we set
\begin{equation}
T_1 =\frac{1}{C\(C_0 (1+M^{-l})\norm{u_0}_{Z^{l,M,0}}\)^{2m}}. 
\end{equation}
Thus, we have $T\ge T_1$, and from the above two estimates, we obtain
\begin{equation*}
\norm{v}_{Z^{l,M,T_1}} \le 
2C_0 (1+M^{-l}) \norm{u_0}_{H^{l}(\R^d)}.
\end{equation*}
To this end, we use Lemma \ref{L:Z-uncertainty}, 
and above last estimate to get
\begin{equation}\label{E:v-UCI}
\begin{aligned}
\int_{\R^d} \abs{v(t,x)}^2 dx \le &\; C_1 \(1+\(\frac{Mr}{2t}\)^d\)
\(\int_{\abs{x}\ge r} \abs{v(t,x)}^2 dx\)^{\theta_0^{1+\frac{Mr}{2t}}}\\
\times&\; \[\(2C_0 (1+M^{-l}) \norm{u_0}_
{H^{l}(\R^d)}\)^2\]^{1-\theta_0^{1+\frac{Mr}{2t}}},
\end{aligned}
\end{equation}
 for all $t\in (0,T_1]$, and $C_1=C_1(d)$ and $\theta_0=\theta_0(d)$ 
 given in Lemma \ref{L:Z-uncertainty}.
Set 
\begin{equation}\label{E:aux-L}
L_1' = C_1 \(1+\(\frac{Mr}{2t}\)^d\)
\[\(2C_0 (1+M^{-l}) \norm{u_0}_
{H^{l}(\R^d)}\)^2\]^{1-\theta_0^{1+\frac{Mr}{2t}}},
\end{equation}
then the above estimate takes the following form
\begin{equation}\label{E:v-UCI}
\begin{aligned}
\int_{\R^d} \abs{v(t,x)}^2 dx \le &\; L_1' 
\(\int_{\abs{x}\ge r} \abs{v(t,x)}^2 dx\)^{\theta_0^{1+\frac{Mr}{2t}}}.
\end{aligned}
\end{equation}

{\it Step 2. $L^2$-bounds for $w$.} 
We first note the $H^l(\R^d)$ bounds for 
$u$ and $v$. That can be achieved by applying the Banach contraction 
principle on the integral representation of $u$ and $v$. In which case,
there exists lifespan
\begin{equation*}
T_2=\frac{1}{C_2\norm{u_0}_{H^l}^{2m}},\quad \text{and} \quad
T_3 =\frac{1}{C_3\( (1+M^{-l})\norm{v_0}_{H^l}\)^{2m}},
\end{equation*} 
for some $C_2=C_2(m,d,K)>0$ and $C_3=C_3(d)>0$ such that
\begin{equation}\label{E:u-bound}
\sup_{t\in[0,T_2]}\norm{u(t)}_{H^{l}} \le 
2 \norm{u_0}_{H^{l}}.
\end{equation}
and 
\begin{equation}\label{E:v-bound}
\sup_{t\in[0,T_3]}\norm{v(t)}_{H^{l}} \le 
2 \norm{v_0}_{H^{l}} \le C_4 (1+M^{-l}) \norm{u_0}_{H^{l}},
\end{equation}
for some $C_4=C_4(d)>0$.
Now, multiplying the equation (\ref{E:w-problem}) by $\bar{w}$, integrating 
over $\R^d$, and taking the the imaginary part, we obtain
\begin{equation}\label{E:w-decomposition}
\begin{aligned}
\frac{d}{dt} \int_{\R^d} \abs{w(t,x)}^2 dx\le&\;
\int_{\R^d} \abs{\(K\ast \abs{u}^{2m}\)\abs{w}^2} dx + 
\int_{\R^d} \abs{\(K\ast \(\(\bar{u}w-v\bar{w})\mathcal{P}_{m-1}
(\abs{u}^2,\abs{v}^2\)\)\)v\bar{w}} dx\\
=&\; I_1(t) + I_2(t)
\end{aligned}
\end{equation}
The estimate for $I_1$ mainly relies on the Proposition \ref{P:B-HktoHk}.
However, estimate for $I_2$ requires some work. We 
start with $I_1$.
By the Hölder's inequality, Proposition \ref{P:B-HktoHk}, 
Sobolev embedding theorem, and 
algebra property for Sobolev spaces, we get
\begin{equation*}
\begin{aligned}
I_1 \le&\; \norm{K\ast \abs{u}^{2m}}_{L_x^{\infty}}\norm{w}_{L_x^2}^2\\
\lesssim&\;_d \norm{K\ast \abs{u}^{2m}}_{H_x^l}\norm{w}_{L_x^2}^2 \\
\lesssim&\;_{d,l,K} \norm{u}^{2m}_{H_x^l}\norm{w}_{L_x^2}^2.
\end{aligned}
\end{equation*}
We shall estimate $I_2$ in two parts. That is, we write 
\begin{equation*}
\begin{aligned}
I_2\le&\; \int_{\R^d} \abs{\(K\ast \(\(\bar{u}w)\mathcal{P}_{m-1}
(\abs{u}^2,\abs{v}^2\)\)\)v\bar{w}} dx +
\int_{\R^d} \abs{\(K\ast \(\(v\bar{w})\mathcal{P}_{m-1}
(\abs{u}^2,\abs{v}^2\)\)\)v\bar{w}} dx\\
=&\; I_{2,1}+I_{2,2}
\end{aligned}
\end{equation*}
and estimate $I_{2,1}$ and $I_{2,2}$. We estimate $I_{2,1}$ and
emphasize that other sum $I_{2,2}$ can be estimated similarly. 
By writing the kernel $K=K_1+K_2\in L^1(\R^d) + L^2(\R^d)$, 
we further decompose $I_{2,1}$ in the following way:
\begin{equation*}
\begin{aligned}
I_{2,1}\le&\; \int_{\R^d} \abs{\(K_1\ast \(\(\bar{u}w)\mathcal{P}_{m-1}
(\abs{u}^2,\abs{v}^2\)\)\)v\bar{w}} dx +
\int_{\R^d} \abs{\(K_2\ast \(\(\bar{u}w)\mathcal{P}_{m-1}
(\abs{u}^2,\abs{v}^2\)\)\)v\bar{w}} dx\\
=&\; I_{2,1,1}+I_{2,1,2}
\end{aligned}
\end{equation*}
Then, applying Hölder's inequality, Young's inequality, and the Sobolev embedding theorem, it follows that
\begin{equation*}
\begin{aligned}
I_{2,1,1} \le&\; \norm{\(K_1\ast \(\(\bar{u}w)\mathcal{P}_{m-1}
(\abs{u}^2,\abs{v}^2\)\)\)v}_{L_x^2} \norm{w}_{L_x^2}\\
\le&\; \norm{K_1\ast \(\(\bar{u}w)\mathcal{P}_{m-1}
(\abs{u}^2,\abs{v}^2\)\)}_{L_x^2} \norm{v}_{L_x^{\infty}}
\norm{w}_{L_x^2}\\
\le&\; \norm{K_1}_{L^1}\norm{\bar{u}w\mathcal{P}_{m-1}
(\abs{u}^2,\abs{v}^2)}_{L_x^2} \norm{v}_{L_x^{\infty}}\norm{w}_{L_x^2}\\
\le&\; \norm{K_1}_{L^1}\norm{\bar{u}\mathcal{P}_{m-1}
(\abs{u}^2,\abs{v}^2)}_{L_x^{\infty}} \norm{v}_{L_x^{\infty}}
\norm{w}_{L_x^2}^2\\
\le&\; \norm{K_1}_{L^1} \norm{u}_{H_x^{l}}\norm{v}_{H_x^{l}}
\norm{\mathcal{P}_{m-1}(\abs{u}^2,\abs{v}^2)}_{H_x^{l}} 
\norm{w}_{L_x^2}^2\\
\le&\; \norm{K_1}_{L^1} \norm{u}_{H_x^{l}}\norm{v}_{H_x^{l}}
\mathcal{P}_{m-1}(\norm{u}_{H_x^{l}}^2,\norm{v}_{H_x^{l}}^2)
\norm{w}_{L_x^2}^2.
\end{aligned}
\end{equation*}
Again, we apply Hölder's inequality, Young's inequality, and 
the Sobolev embedding theorem to estimate $I_{2,1,2}$. 
The first two steps are exactly the same as before; therefore, 
we present the computation starting from the third step.
\begin{equation*}
\begin{aligned}
I_{2,1,2} 
\le&\; \norm{K_2}_{L^2}\norm{\bar{u}w\mathcal{P}_{m-1}
(\abs{u}^2,\abs{v}^2)}_{L_x^1} \norm{v}_{L_x^{\infty}}
\norm{w}_{L_x^2}\\
\le&\; \norm{K_2}_{L^2}\norm{\bar{u}\mathcal{P}_{m-1}
(\abs{u}^2,\abs{v}^2)}_{L_x^{2}} \norm{v}_{L_x^{\infty}}
\norm{w}_{L_x^2}^2\\
\le&\; \norm{K_2}_{L^2} \norm{u}_{H_x^{l}}\norm{v}_{H_x^{l}}
\mathcal{P}_{m-1}(\norm{u}_{H_x^{l}}^2,\norm{v}_{H_x^{l}}^2)
\norm{w}_{L_x^2}^2.
\end{aligned}
\end{equation*}
From these two estimates, it follows that
\begin{equation*}
I_{2,1}\lesssim_{K} \norm{u}_{H^{l}}\norm{v}_{H^{l}}
\mathcal{P}_{m-1}(\norm{u}_{H^{l}}^2,\norm{v}_{H^{l}}^2)
\norm{w}_{L^2}^2.
\end{equation*}
Similarly, we obtain
\begin{equation*}
I_{2,2}\lesssim_{K} \norm{v}_{H^{l}}^2
\mathcal{P}_{m-1}(\norm{u}_{H^{l}}^2,\norm{v}_{H^{l}}^2)
\norm{w}_{L^2}^2.
\end{equation*}
Hence, we get
\begin{equation*}
\begin{aligned}
I_{2}\lesssim&\;_{K} \norm{v}_{H^{l}}
\(\norm{u}_{H^{l}}+\norm{v}_{H^{l}}\)
\mathcal{P}_{m-1}(\norm{u}_{H^{l}}^2,\norm{v}_{H^{l}}^2)
\norm{w}_{L^2}^2\\
=&\; \(\mathcal{P}_{2m-1}(\norm{u}_{H^{l}},\norm{v}_{H^{l}}) 
+ \norm{v}_{H^{l}}^{2m}\)\norm{w}_{L^2}^2.
\end{aligned}
\end{equation*}
Then, for $C_5=\max\{C C_0^{2m}, C_2, C_3\}$, and 
\begin{equation*}
T_4 =\frac{1}{C_5\( (1+M^{-l})\norm{u_0}_{H^l}\)^{2m}},
\end{equation*} 
we have $T_4\le \{T_1,T_2,T_3\}$, and
from the estimates for $I_1$, $I_2$
and equation (\ref{E:w-decomposition}), we arrive at 
\begin{equation*}
\begin{aligned}
\frac{d}{dt} \int_{\R^d} \abs{w(t,x)}^2 dx\le&\;
C_6\sup_{t\in [0,T_4]}
\mathcal{P}_{2m}(\norm{u}_{H^{l}},\norm{v}_{H^{l}}) 
\norm{w}_{L^2}^2,
\end{aligned}
\end{equation*}
for some $C_6=C_6(l,d,K)$.
Also, from the equations (\ref{E:u-bound}) and (\ref{E:v-bound}),
we have 
\begin{equation*}
\sup_{t\in [0,T_4]}
\mathcal{P}_{2m}(\norm{u}_{H^{l}},\norm{v}_{H^{l}}) 
\le C_7 M^l \((1+M^{-l})^{2m+1}-1\) \norm{u_0}_{H^l}^{2m},
\end{equation*} 
for some $C_7=C_7(m,d,K)$. 
Now, set
\begin{equation}
C_8 = C_6 C_7 M^l \((1+M^{-l})^{2m+1}-1\) \norm{u_0}_{H^l}^{2m}.
\end{equation}
Therefore, for $t\in [0,T_4]$, we obtain
\begin{equation*}
\begin{aligned}
\frac{d}{dt} \int_{\R^d} \abs{w(t,x)}^2 dx\lesssim&\; C_8
\int_{\R^d}\abs{w(t,x)}^2 dx.
\end{aligned}
\end{equation*}
Using the Gronwall inequality, we get
\begin{equation*}
\begin{aligned}
 \int_{\R^d} \abs{w(t,x)}^2 dx\le&\; e^{C_8 t}
\int_{\R^d}\abs{w(0,x)}^2 dx.
\end{aligned}
\end{equation*}
Which by definition of $w(0,x) = \chi(x)u_0(x)$ gives
\begin{equation}\label{E:w-L^2}
\begin{aligned}
 \int_{\R^d} \abs{w(t,x)}^2 dx\le&\; e^{C_8 t}
\int_{\abs{x}\ge M/2}\abs{u_0}^2 dx.
\end{aligned}
\end{equation}

{\it Step 3. Unique continuation estimates for $u$.}
Fix $t\in (0,T_4]$.
Using the decomposition of $u=v+w$, it follows 
that
\begin{equation*}
 \int_{\R^d} \abs{u(t,x)}^2 dx \le
2 \(\int_{\R^d} \abs{v(t,x)}^2 dx  +
\int_{\R^d}\abs{w(t,x)}^2 dx\).
\end{equation*}
Using the estimates proved in equation (\ref{E:v-UCI}) and 
(\ref{E:w-L^2}), we 
have
\begin{equation*}
\int_{\R^d} \abs{u(t,x)}^2 dx \le
2L_1'\(\int_{\abs{x}\ge r} \abs{v(t,x)}^2 dx\)^{\theta_0^{1+\frac{Mr}{2t}}}
+
2e^{C_8 t}\int_{\abs{x}\ge M/2}\abs{u_0}^2 dx,
\end{equation*}
where $L_1'$ is given in equation (\ref{E:aux-L}).
Substituting $v=u-w$, we obtain
\begin{equation*}
\begin{aligned}
\int_{\R^d} \abs{u(t,x)}^2 dx \le&\;
4L_1'\(\int_{\abs{x}\ge r} \abs{u(t,x)}^2 dx\)^{\theta_0^{1+\frac{Mr}{2t}}}
+
4L_1'\(\int_{\abs{x}\ge r} \abs{w(t,x)}^2 dx\)^{\theta_0^{1+\frac{Mr}{2t}}}\\
&\;
+
2e^{C_8 t}\int_{\abs{x}\ge M/2}\abs{u_0}^2 dx\\
\le&\;
4L_1'\(\int_{\abs{x}\ge r} \abs{u(t,x)}^2 dx\)^{\theta_0^{1+\frac{Mr}{2t}}}
+
4L_1'\(2e^{C_8 t}\int_{\abs{x}\ge M/2}\abs{u_0}^2 dx\)
^{\theta_0^{1+\frac{Mr}{2t}}}\\
&\;
+
2e^{C_8 t}\int_{\abs{x}\ge M/2}\abs{u_0}^2 dx.
\end{aligned}
\end{equation*}
Which can be written in the following form:
\begin{equation*}
\int_{\R^d} \abs{u(t,x)}^2 dx
\le
L_1\(\int_{\abs{x}\ge r} \abs{u(t,x)}^2 dx\)^{\theta}
+
L_2 \(\int_{\abs{x}\ge M}\abs{u_0}^2 dx\)^{\theta},
\end{equation*}
where
$\theta = \theta_0^{1+\frac{Mr}{t}}$,
\begin{equation}\label{E:aux-L}
L_1 = C_1 \(1+\(\frac{Mr}{t}\)^d\)
\[\(2C_0 (1+2^{-l}M^{-l}) \norm{u_0}_
{H^{l}(\R^d)}\)^2\]^{1-\theta},
\end{equation}
and 
\begin{equation*}
L_2 = 2e^{C_8 t}\(4L_1+\(\int_{\R^d}\abs{u_0}^2 dx\)^{1-\theta}\).
\end{equation*}
Then the result follows from mass conservation.
\qed

\section*{Declaration of AI use}
ChatGPT was used to improve the presentation of the introduction, 
assist with the literature review, and verify Proposition \ref{P:B-HktoHk}.
The authors take full responsibility for the mathematical arguments and 
the final content of the manuscript.
\section*{Conflict of Interest}
The authors declare no conflicts of interest.

\section*{Acknowledgment}
D.~G.~B. is grateful to an ANRF-MATRICS Grant ANRF/ARGM/2025/000580/MTR.

\bibliographystyle{amsplain}
\bibliography{v0-UCIHEUP}

@article {Zhang-1992,
    AUTHOR = {Zhang, Bing Yu},
     TITLE = {Unique continuation for the {K}orteweg-de {V}ries equation},
   JOURNAL = {SIAM J. Math. Anal.},
  FJOURNAL = {SIAM Journal on Mathematical Analysis},
    VOLUME = {23},
      YEAR = {1992},
    NUMBER = {1},
     PAGES = {55--71},
      ISSN = {0036-1410},
   MRCLASS = {35Q53 (34A55 34L25 35B60)},
  MRNUMBER = {1145162},
MRREVIEWER = {Mehmet\ Can},
       DOI = {10.1137/0523004},
       URL = {https://doi.org/10.1137/0523004},
}

@article {Bourgain-1997,
    AUTHOR = {Bourgain, Jean},
     TITLE = {On the compactness of the support of solutions of dispersive
              equations},
   JOURNAL = {Internat. Math. Res. Notices},
  FJOURNAL = {International Mathematics Research Notices},
      YEAR = {1997},
    NUMBER = {9},
     PAGES = {437--447},
      ISSN = {1073-7928,1687-0247},
   MRCLASS = {35Q53},
  MRNUMBER = {1443322},
MRREVIEWER = {Spyridon\ Kamvissis},
       DOI = {10.1155/S1073792897000305},
       URL = {https://doi.org/10.1155/S1073792897000305},
}

@article {Bhimani-Haque,
    AUTHOR = {Bhimani, Divyang G. and Haque, Saikatul},
     TITLE = {Strong ill-posedness for fractional {H}artree and cubic {NLS}
              equations},
   JOURNAL = {J. Funct. Anal.},
  FJOURNAL = {Journal of Functional Analysis},
    VOLUME = {285},
      YEAR = {2023},
    NUMBER = {11},
     PAGES = {Paper No. 110157, 47},
      ISSN = {0022-1236,1096-0783},
   MRCLASS = {35Q55 (35A01 42B35)},
  MRNUMBER = {4641036},
MRREVIEWER = {Piero\ Antonio\ D'Ancona},
       DOI = {10.1016/j.jfa.2023.110157},
       URL = {https://doi.org/10.1016/j.jfa.2023.110157},
}

@article {Manna-2019,
    AUTHOR = {Manna, Ramesh},
     TITLE = {The {C}auchy problem for non-linear higher order {H}artree
              type equation in modulation spaces},
   JOURNAL = {J. Fourier Anal. Appl.},
  FJOURNAL = {The Journal of Fourier Analysis and Applications},
    VOLUME = {25},
      YEAR = {2019},
    NUMBER = {4},
     PAGES = {1319--1349},
      ISSN = {1069-5869,1531-5851},
   MRCLASS = {35Q55 (35A01 35G25 42B35)},
  MRNUMBER = {3977119},
MRREVIEWER = {Pavel\ I.\ Naumkin},
       DOI = {10.1007/s00041-018-9629-z},
       URL = {https://doi.org/10.1007/s00041-018-9629-z},
}

@article {Manna-2022,
    AUTHOR = {Manna, Ramesh},
     TITLE = {On the existence of global solutions of the {H}artree equation
              for initial data in the modulation space {$M^{p,q}(\Bbb R)$}},
   JOURNAL = {J. Differential Equations},
  FJOURNAL = {Journal of Differential Equations},
    VOLUME = {317},
      YEAR = {2022},
     PAGES = {70--88},
      ISSN = {0022-0396,1090-2732},
   MRCLASS = {35Q55 (35A01 42B35)},
  MRNUMBER = {4379880},
       DOI = {10.1016/j.jde.2022.02.003},
       URL = {https://doi.org/10.1016/j.jde.2022.02.003},
}

@article {Bhimani-2016,
    AUTHOR = {Bhimani, Divyang G.},
     TITLE = {The {C}auchy problem for the {H}artree type equation in
              modulation spaces},
   JOURNAL = {Nonlinear Anal.},
  FJOURNAL = {Nonlinear Analysis. Theory, Methods \& Applications. An
              International Multidisciplinary Journal},
    VOLUME = {130},
      YEAR = {2016},
     PAGES = {190--201},
      ISSN = {0362-546X,1873-5215},
   MRCLASS = {35Q55 (35B30 42B35)},
  MRNUMBER = {3424616},
       DOI = {10.1016/j.na.2015.10.002},
       URL = {https://doi.org/10.1016/j.na.2015.10.002},
}

@article {Hayashi-Saitoh,
    AUTHOR = {Hayashi, Nakao and Saitoh, Saburou},
     TITLE = {Analyticity and global existence of small solutions to some
              nonlinear {S}chr\"{o}dinger equations},
   JOURNAL = {Comm. Math. Phys.},
  FJOURNAL = {Communications in Mathematical Physics},
    VOLUME = {129},
      YEAR = {1990},
    NUMBER = {1},
     PAGES = {27--41},
      ISSN = {0010-3616,1432-0916},
   MRCLASS = {35Q55 (35A05)},
  MRNUMBER = {1046275},
MRREVIEWER = {Tuncay\ Aktosun},
       URL = {http://projecteuclid.org/euclid.cmp/1104180643},
}

@article {Hayashi-1990,
    AUTHOR = {Hayashi, Nakao},
     TITLE = {Global existence of small analytic solutions to nonlinear
              {S}chr\"{o}dinger equations},
   JOURNAL = {Duke Math. J.},
  FJOURNAL = {Duke Mathematical Journal},
    VOLUME = {60},
      YEAR = {1990},
    NUMBER = {3},
     PAGES = {717--727},
      ISSN = {0012-7094,1547-7398},
   MRCLASS = {35Q55},
  MRNUMBER = {1054532},
       DOI = {10.1215/S0012-7094-90-06029-6},
       URL = {https://doi.org/10.1215/S0012-7094-90-06029-6},
}

@article {Hayashi-1992,
    AUTHOR = {Hayashi, Nakao},
     TITLE = {Smoothing effect of small analytic solutions to nonlinear
              {S}chr\"{o}dinger equations},
   JOURNAL = {Ann. Inst. H. Poincar\'{e} Phys. Th\'{e}or.},
  FJOURNAL = {Annales de l'Institut Henri Poincar\'{e}. Physique
              Th\'{e}orique},
    VOLUME = {57},
      YEAR = {1992},
    NUMBER = {4},
     PAGES = {385--394},
      ISSN = {0246-0211},
   MRCLASS = {35Q55 (35B05)},
  MRNUMBER = {1198983},
       URL = {http://www.numdam.org/item?id=AIHPA_1992__57_4_385_0},
}

@article {Hoshino,
    AUTHOR = {Hoshino, Gaku},
     TITLE = {Global well-posedness and analytic smoothing effect for the
              dissipative nonlinear {S}chr\"{o}dinger equations},
   JOURNAL = {J. Dynam. Differential Equations},
  FJOURNAL = {Journal of Dynamics and Differential Equations},
    VOLUME = {31},
      YEAR = {2019},
    NUMBER = {4},
     PAGES = {2339--2351},
      ISSN = {1040-7294,1572-9222},
   MRCLASS = {35Q55 (35B30)},
  MRNUMBER = {4028577},
       DOI = {10.1007/s10884-018-9709-4},
       URL = {https://doi.org/10.1007/s10884-018-9709-4},
}

@article {Sasaki,
    AUTHOR = {Sasaki, Hironobu},
     TITLE = {Small analytic solutions to the {H}artree equation},
   JOURNAL = {J. Funct. Anal.},
  FJOURNAL = {Journal of Functional Analysis},
    VOLUME = {270},
      YEAR = {2016},
    NUMBER = {3},
     PAGES = {1064--1090},
      ISSN = {0022-1236,1096-0783},
   MRCLASS = {35Q55 (35B65 35G25)},
  MRNUMBER = {3438330},
MRREVIEWER = {Tohru\ Ozawa},
       DOI = {10.1016/j.jfa.2015.11.001},
       URL = {https://doi.org/10.1016/j.jfa.2015.11.001},
}

@article {Hayashi,
    AUTHOR = {Hayashi, Nakao and Tsutsumi, Yoshio},
     TITLE = {Scattering theory for {H}artree type equations},
   JOURNAL = {Ann. Inst. H. Poincar\'{e} Phys. Th\'{e}or.},
  FJOURNAL = {Annales de l'Institut Henri Poincar\'{e}. Physique
              Th\'{e}orique},
    VOLUME = {46},
      YEAR = {1987},
    NUMBER = {2},
     PAGES = {187--213},
      ISSN = {0246-0211},
   MRCLASS = {81F05 (35P25 35Q20 81G45)},
  MRNUMBER = {887147},
MRREVIEWER = {Gustavo\ Perla\ Menzala},
       URL = {http://www.numdam.org/item?id=AIHPB_1987__46_2_187_0},
}

@article {Ginibre,
    AUTHOR = {Ginibre, J. and Ozawa, T.},
     TITLE = {Long range scattering for nonlinear {S}chr\"{o}dinger and
              {H}artree equations in space dimension {$n\geq 2$}},
   JOURNAL = {Comm. Math. Phys.},
  FJOURNAL = {Communications in Mathematical Physics},
    VOLUME = {151},
      YEAR = {1993},
    NUMBER = {3},
     PAGES = {619--645},
      ISSN = {0010-3616,1432-0916},
   MRCLASS = {35Q55 (81U05)},
  MRNUMBER = {1207269},
MRREVIEWER = {Nakao\ Hayashi},
       URL = {http://projecteuclid.org/euclid.cmp/1104252243},
}

@article {Hayashi-Naumkin,
    AUTHOR = {Hayashi, Nakao and Naumkin, Pavel I.},
     TITLE = {Asymptotics for large time of solutions to the nonlinear
              {S}chr\"{o}dinger and {H}artree equations},
   JOURNAL = {Amer. J. Math.},
  FJOURNAL = {American Journal of Mathematics},
    VOLUME = {120},
      YEAR = {1998},
    NUMBER = {2},
     PAGES = {369--389},
      ISSN = {0002-9327,1080-6377},
   MRCLASS = {35Q55 (35B40 81Q05)},
  MRNUMBER = {1613646},
MRREVIEWER = {Tohru\ Ozawa},
       URL =
              {http://muse.jhu.edu/journals/american_journal_of_mathematics/v120/120.2hayashi.pdf},
}

@article {Ginibre-Velo,
    AUTHOR = {Ginibre, Jean and Velo, Giorgio},
     TITLE = {On a class of nonlinear {S}chr\"{o}dinger equations with
              nonlocal interaction},
   JOURNAL = {Math. Z.},
  FJOURNAL = {Mathematische Zeitschrift},
    VOLUME = {170},
      YEAR = {1980},
    NUMBER = {2},
     PAGES = {109--136},
      ISSN = {0025-5874,1432-1823},
   MRCLASS = {35J10 (35P25 81C05)},
  MRNUMBER = {562582},
MRREVIEWER = {James\ S.\ Howland},
       DOI = {10.1007/BF01214768},
       URL = {https://doi.org/10.1007/BF01214768},
}

@article {Chadam-Glassey,
    AUTHOR = {Chadam, J. M. and Glassey, R. T.},
     TITLE = {Global existence of solutions to the {C}auchy problem for
              time-dependent {H}artree equations},
   JOURNAL = {J. Mathematical Phys.},
  FJOURNAL = {Journal of Mathematical Physics},
    VOLUME = {16},
      YEAR = {1975},
     PAGES = {1122--1130},
      ISSN = {0022-2488,1089-7658},
   MRCLASS = {81.45},
  MRNUMBER = {413843},
       DOI = {10.1063/1.522642},
       URL = {https://doi.org/10.1063/1.522642},
}

@article {Huang-Soffer,
    AUTHOR = {Huang, Shanlin and Soffer, Avy},
     TITLE = {Uncertainty principle, minimal escape velocities, and
              observability inequalities for {S}chr\"{o}dinger equations},
   JOURNAL = {Amer. J. Math.},
  FJOURNAL = {American Journal of Mathematics},
    VOLUME = {143},
      YEAR = {2021},
    NUMBER = {3},
     PAGES = {753--781},
      ISSN = {0002-9327,1080-6377},
   MRCLASS = {35Q55 (42B10 47D08 93B07)},
  MRNUMBER = {4270256},
       DOI = {10.1353/ajm.2021.0018},
       URL = {https://doi.org/10.1353/ajm.2021.0018},
}

@article {Wang.et.al,
    AUTHOR = {Wang, Gengsheng and Wang, Ming and Zhang, Yubiao},
     TITLE = {Observability and unique continuation inequalities for the
              {S}chr\"{o}dinger equation},
   JOURNAL = {J. Eur. Math. Soc. (JEMS)},
  FJOURNAL = {Journal of the European Mathematical Society (JEMS)},
    VOLUME = {21},
      YEAR = {2019},
    NUMBER = {11},
     PAGES = {3513--3572},
      ISSN = {1435-9855,1435-9863},
   MRCLASS = {93B07 (35B60 35Q41)},
  MRNUMBER = {4012344},
MRREVIEWER = {Maur\'{\i}cio\ Cardoso\ Santos},
       DOI = {10.4171/JEMS/908},
       URL = {https://doi.org/10.4171/JEMS/908},
}

@article {Jaming,
    AUTHOR = {Jaming, Philippe},
     TITLE = {Nazarov's uncertainty principles in higher dimension},
   JOURNAL = {J. Approx. Theory},
  FJOURNAL = {Journal of Approximation Theory},
    VOLUME = {149},
      YEAR = {2007},
    NUMBER = {1},
     PAGES = {30--41},
      ISSN = {0021-9045,1096-0430},
   MRCLASS = {42B10 (26D15)},
  MRNUMBER = {2371612},
MRREVIEWER = {Gerald\ B.\ Folland},
       DOI = {10.1016/j.jat.2007.04.005},
       URL = {https://doi.org/10.1016/j.jat.2007.04.005},
}

@article {Nazarov,
    AUTHOR = {Nazarov, F. L.},
     TITLE = {Local estimates for exponential polynomials and their
              applications to inequalities of the uncertainty principle
              type},
   JOURNAL = {Algebra i Analiz},
  FJOURNAL = {Rossi\u{\i}skaya Akademiya Nauk. Algebra i Analiz},
    VOLUME = {5},
      YEAR = {1993},
    NUMBER = {4},
     PAGES = {3--66},
      ISSN = {0234-0852},
   MRCLASS = {42A05 (42A55 42A63)},
  MRNUMBER = {1246419},
MRREVIEWER = {H.\ H.\ McFaden},
}

@article {Amrein-Berthier,
    AUTHOR = {Amrein, W. O. and Berthier, A. M.},
     TITLE = {On support properties of {$L^{p}$}-functions and their
              {F}ourier transforms},
   JOURNAL = {J. Functional Analysis},
  FJOURNAL = {Journal of Functional Analysis},
    VOLUME = {24},
      YEAR = {1977},
    NUMBER = {3},
     PAGES = {258--267},
      ISSN = {0022-1236},
   MRCLASS = {42A68 (46E30)},
  MRNUMBER = {461025},
MRREVIEWER = {Teruo\ Ikebe},
       DOI = {10.1016/0022-1236(77)90056-8},
       URL = {https://doi.org/10.1016/0022-1236(77)90056-8},
}

@article {Kenig.et.al-2003,
    AUTHOR = {Kenig, Carlos E. and Ponce, Gustavo and Vega, Luis},
     TITLE = {On unique continuation for nonlinear {S}chr\"{o}dinger
              equations},
   JOURNAL = {Comm. Pure Appl. Math.},
  FJOURNAL = {Communications on Pure and Applied Mathematics},
    VOLUME = {56},
      YEAR = {2003},
    NUMBER = {9},
     PAGES = {1247--1262},
      ISSN = {0010-3640,1097-0312},
   MRCLASS = {35Q53 (35B60)},
  MRNUMBER = {1980854},
MRREVIEWER = {Markus\ Kunze},
       DOI = {10.1002/cpa.10094},
       URL = {https://doi.org/10.1002/cpa.10094},
}

@article {Ionescu-Kenig-2006,
    AUTHOR = {Ionescu, Alexandru D. and Kenig, Carlos E.},
     TITLE = {Uniqueness properties of solutions of {S}chr\"{o}dinger
              equations},
   JOURNAL = {J. Funct. Anal.},
  FJOURNAL = {Journal of Functional Analysis},
    VOLUME = {232},
      YEAR = {2006},
    NUMBER = {1},
     PAGES = {90--136},
      ISSN = {0022-1236,1096-0783},
   MRCLASS = {35Q55},
  MRNUMBER = {2200168},
MRREVIEWER = {Barbara\ Prinari},
       DOI = {10.1016/j.jfa.2005.06.005},
       URL = {https://doi.org/10.1016/j.jfa.2005.06.005},
}

@article {Ionescu-Kenig-2004,
    AUTHOR = {Ionescu, Alexandru D. and Kenig, Carlos E.},
     TITLE = {{$L^p$} {C}arleman inequalities and uniqueness of solutions of
              nonlinear {S}chr\"{o}dinger equations},
   JOURNAL = {Acta Math.},
  FJOURNAL = {Acta Mathematica},
    VOLUME = {193},
      YEAR = {2004},
    NUMBER = {2},
     PAGES = {193--239},
      ISSN = {0001-5962,1871-2509},
   MRCLASS = {35Q55 (35B45)},
  MRNUMBER = {2134866},
MRREVIEWER = {Thierry\ Cazenave},
       DOI = {10.1007/BF02392564},
       URL = {https://doi.org/10.1007/BF02392564},
}

@article {Benedicks,
    AUTHOR = {Benedicks, Michael},
     TITLE = {On {F}ourier transforms of functions supported on sets of
              finite {L}ebesgue measure},
   JOURNAL = {J. Math. Anal. Appl.},
  FJOURNAL = {Journal of Mathematical Analysis and Applications},
    VOLUME = {106},
      YEAR = {1985},
    NUMBER = {1},
     PAGES = {180--183},
      ISSN = {0022-247X},
   MRCLASS = {43A25 (42B10)},
  MRNUMBER = {780328},
MRREVIEWER = {S.\ Hartman},
       DOI = {10.1016/0022-247X(85)90140-4},
       URL = {https://doi.org/10.1016/0022-247X(85)90140-4},
}

@incollection {Cowling-Price,
    AUTHOR = {Cowling, Michael and Price, John F.},
     TITLE = {Generalisations of {H}eisenberg's inequality},
 BOOKTITLE = {Harmonic analysis ({C}ortona, 1982)},
    SERIES = {Lecture Notes in Math.},
    VOLUME = {992},
     PAGES = {443--449},
 PUBLISHER = {Springer, Berlin},
      YEAR = {1983},
      ISBN = {3-540-12299-0},
   MRCLASS = {42A05 (46E30 81B05 81C25)},
  MRNUMBER = {729369},
MRREVIEWER = {Colin\ C.\ Graham},
       DOI = {10.1007/BFb0069174},
       URL = {https://doi.org/10.1007/BFb0069174},
}

@article {Wang-Li-Huang,
    AUTHOR = {Wang, Ming and Li, Ze and Huang, Shanlin},
     TITLE = {Unique continuation inequalities for nonlinear
              {S}chr\"{o}dinger equations based on uncertainty principles},
   JOURNAL = {Indiana Univ. Math. J.},
  FJOURNAL = {Indiana University Mathematics Journal},
    VOLUME = {72},
      YEAR = {2023},
    NUMBER = {1},
     PAGES = {133--163},
      ISSN = {0022-2518,1943-5258},
   MRCLASS = {35Q40 (42B37)},
  MRNUMBER = {4557071},
MRREVIEWER = {Piero\ Antonio\ D'Ancona},
       DOI = {10.1512/iumj.2023.72.9135},
       URL = {https://doi.org/10.1512/iumj.2023.72.9135},
}

@article {Cowling.et.al.-2010,
    AUTHOR = {Cowling, M. and Escauriaza, L. and Kenig, C. E. and Ponce, G.
              and Vega, L.},
     TITLE = {The {H}ardy uncertainty principle revisited},
   JOURNAL = {Indiana Univ. Math. J.},
  FJOURNAL = {Indiana University Mathematics Journal},
    VOLUME = {59},
      YEAR = {2010},
    NUMBER = {6},
     PAGES = {2007--2025},
      ISSN = {0022-2518,1943-5258},
   MRCLASS = {42B30},
  MRNUMBER = {2919746},
MRREVIEWER = {E.\ K.\ Narayanan},
       DOI = {10.1512/iumj.2010.59.4395},
       URL = {https://doi.org/10.1512/iumj.2010.59.4395},
}

@article {Escauriaza.et.al.-2006,
    AUTHOR = {Escauriaza, L. and Kenig, C. E. and Ponce, G. and Vega, L.},
     TITLE = {On uniqueness properties of solutions of {S}chr\"odinger
              equations},
   JOURNAL = {Comm. Partial Differential Equations},
  FJOURNAL = {Communications in Partial Differential Equations},
    VOLUME = {31},
      YEAR = {2006},
    NUMBER = {10-12},
     PAGES = {1811--1823},
      ISSN = {0360-5302,1532-4133},
   MRCLASS = {35Q40 (35Q55)},
  MRNUMBER = {2273975},
MRREVIEWER = {Woodford\ W.\ Zachary},
       DOI = {10.1080/03605300500530446},
       URL = {https://doi.org/10.1080/03605300500530446},
}

@article {Escauriaza.et.al.-2008,
    AUTHOR = {Escauriaza, L. and Kenig, C. E. and Ponce, G. and Vega, L.},
     TITLE = {Hardy's uncertainty principle, convexity and {S}chr\"odinger
              evolutions},
   JOURNAL = {J. Eur. Math. Soc. (JEMS)},
  FJOURNAL = {Journal of the European Mathematical Society (JEMS)},
    VOLUME = {10},
      YEAR = {2008},
    NUMBER = {4},
     PAGES = {883--907},
      ISSN = {1435-9855,1435-9863},
   MRCLASS = {35Q40 (35Q55)},
  MRNUMBER = {2443923},
MRREVIEWER = {Fumihiko\ Nakano},
       DOI = {10.4171/JEMS/134},
       URL = {https://doi.org/10.4171/JEMS/134},
}

@article {Escauriaza.et.al.-2010,
    AUTHOR = {Escauriaza, Luis and Kenig, Carlos E. and Ponce, Gustavo and
              Vega, Luis},
     TITLE = {The sharp {H}ardy uncertainty principle for {S}chr\"odinger
              evolutions},
   JOURNAL = {Duke Math. J.},
  FJOURNAL = {Duke Mathematical Journal},
    VOLUME = {155},
      YEAR = {2010},
    NUMBER = {1},
     PAGES = {163--187},
      ISSN = {0012-7094,1547-7398},
   MRCLASS = {35Q41 (35B45)},
  MRNUMBER = {2730375},
MRREVIEWER = {Boris\ Ettinger},
       DOI = {10.1215/00127094-2010-053},
       URL = {https://doi.org/10.1215/00127094-2010-053},
}

@article{Hardy,
    author = {Hardy, G. H.},
    title = "{A Theorem Concerning Fourier Transforms}",
    journal = {Journal of the London Mathematical Society},
    volume = {s1-8},
    number = {3},
    pages = {227-231},
    year = {1933},
    month = {07},
    issn = {0024-6107},
    doi = {10.1112/jlms/s1-8.3.227},
    url = {https://doi.org/10.1112/jlms/s1-8.3.227},
    eprint = {https://academic.oup.com/jlms/article-pdf/s1-8/3/227/2363501/s1-8-3-227.pdf},
}

\end{document}